\documentclass[11pt]{amsart}
\usepackage[marginratio=1:1]{geometry}
\usepackage{color}
\definecolor{refs}{rgb}{0.7,0,0}
\definecolor{ext}{RGB}{112,112,112}
\definecolor{cite}{RGB}{034,113,179}
\usepackage[colorlinks=true,citecolor=cite,linkcolor=refs,urlcolor=ext,backref=page]{hyperref}

\newtheorem{theorem}{Theorem}[section]
\newtheorem{lemma}[theorem]{Lemma}

\newtheorem{proposition}[theorem]{Proposition}

\theoremstyle{definition}
\newtheorem{definition}[theorem]{Definition}
\newtheorem{remark}{Remark}
\newtheorem*{example}{Example}

\newcommand{\mycomment}[1]{}

\title{Null geodesics and rigidity of cone structures in dimension three}

\author[W.~Kry\'nski]{Wojciech Kry\'nski}
\address{Institute of Mathematics, Polish Academy of Sciences, ul. \'Sniadeckich 8, 00-656 Warszawa, Poland}

\email{krynski@impan.pl}


\newcommand{\R}{\mathbb{R}}
\newcommand{\C}{\mathbb{C}}

\newcommand{\PP}{\mathbb{P}}

\newcommand{\rk}{\operatorname{rk}}

\newcommand{\Id}{\mathrm{Id}}

\newcommand{\spn}{\mathrm{span}}

\newcommand{\DD}{\mathcal{D}}
\newcommand{\EE}{\mathcal{E}}
\newcommand{\VV}{\mathcal{V}}

\newcommand{\XX}{\mathcal{X}}

\newcommand{\CC}{\mathcal{C}}

\newcommand{\vp}{\varphi}

\newcommand{\Set}{\mathfrak{S}}

\newcommand{\RR}{\mathcal{R}}

\begin{document}
\date{\today}
\maketitle

\begin{abstract}
We study three-dimensional cone structures whose intrinsic null geodesics are unparametrized geodesics of a torsion-free connection.
We prove that an isotrivial structure admitting such a connection is locally flat for a generic model curve. Moreover, the connection is projectively flat and the corresponding third-order ODE is contact equivalent to a linear equation.
We give an explicit sufficient condition on the model curve in terms of its Wilczynski invariant and its derivatives at a single point. Finally, for holomorphic isotrivial cone structures modelled on smooth curves of degree at least three, we prove that local flatness is equivalent both to the existence of a compatible projective class and to the extension of the characteristic conic connection to the full fibres. 
\end{abstract}

\section{Introduction}
Throughout this paper, we study the local geometry of cone structures in dimension three. We consider smooth structures in the real category and holomorphic structures in the complex category. A \emph{cone structure} is understood as a field of cones in the tangent bundle, or equivalently as a field of projective curves in the projectivized tangent bundle. A cone structure is called \emph{isotrivial} with model $\CC_0\subset\PP^2$ if, at every point, the corresponding curve in the projectivized tangent space is projectively equivalent to $\CC_0$.

Cone structures generalize Lorentzian conformal metrics and, from this viewpoint, are also studied in the context of \emph{causal geometry} \cite{HS,HS2,M}. Causal structures in space-time are particularly important at large scales \cite{HKM,R,S}. Here, however, we concentrate on their local properties. In dimension three, any non-degenerate cone structure can be obtained locally from a scalar third-order ordinary differential equation \cite{HS}. This gives a twistor correspondence in which points of the underlying manifold are represented by curves in the twistor space. Two points are null-separated if the corresponding curves intersect. Lorentzian conformal structures are characterized in this description by the vanishing of the W\"unschmann invariant \cite{Wun,FKN,T}. Their cones are quadratic, so they are isotrivial with the rational normal curve $(s:t)\mapsto(s^2:st:t^2)$ as their model. 

The null geodesics of a non-degenerate cone structure are defined intrinsically \cite{HS2}, as explained in Section~\ref{sec:preliminaries}. These are special curves whose tangent directions lie in the cones. In this paper, we ask when they are geodesics of a projective class of torsion-free connections on $M$. Such a class plays the role of a Weyl connection in the conformal case.

\begin{definition}\label{def:comp}
A projective class $[\nabla]$ is said to be \emph{compatible} with a cone structure $(M,\CC)$ if the intrinsic null geodesics of $\CC$ are unparametrized geodesics of $[\nabla]$.
\end{definition}

It turns out that the existence of a compatible projective class is a restrictive condition. In fact, our main result states that isotrivial structures admitting a compatible projective structure are necessarily flat for generic model curves $\CC_0$. To state the theorem, we denote by $\mathfrak V$ the space of immersed curves in $\PP^2$, equipped with the weak Whitney $C^\infty$ topology (see Section \ref{sec:preliminaries}).

\begin{theorem}\label{thm:main}
There exists an open dense subset $\Set\subset\mathfrak V$ such that any isotrivial three-dimensional cone structure $(M,\CC)$ modelled on $\CC_0\in\Set$ and admitting a compatible projective structure $[\nabla]$ is locally flat, i.e. it is locally equivalent to the cone structure obtained by translating $\CC_0$ from the origin to every point of the vector space. Moreover, the projective structure includes the flat connection and the corresponding third-order ODE is contact equivalent to a linear third-order ODE.
\end{theorem}

We also give an explicit sufficient condition for $\CC_0\in\Set$ in terms of the Wilczynski invariant, denoted by $W$, which is a relative projective invariant of plane curves. Recall that the aforementioned W\"unschmann invariant of the associated ODE is, up to normalization, the Wilczynski invariant of its linearization along a solution \cite{Dub,HS} (see also \cite{DT}). Below, we write $W_j=\partial_\lambda^jW$, where $\lambda$ is a parameter on $\CC_0$ from the distinguished class of projective parameters, corresponding to the Laguerre--Forsyth normal form of linear equations.

\begin{theorem}\label{thm:invariant}
Let $\CC_0$ be an immersed curve in $\PP^2$ and let $\RR(W_0,\ldots,W_{10})$ be the nonzero differential polynomial in \eqref{eq:determinant} depending on the derivatives of the Wilczynski invariant of $\CC_0$ up to order 10. If, at one non-degenerate point, $\mathcal R$ is nonzero, then $\CC_0\in\Set$.
\end{theorem}

Let us point out that this criterion may give a proper subset of $\Set$, and that a lower-order sufficient condition may be possible.

We stress that Theorems \ref{thm:main} and \ref{thm:invariant} rely on the analysis of the cones at non-degenerate points of $\CC_0$. In some cases, however, additional information comes from inflection points on $\CC_0$. This is important, in particular, for the study of cone structures modelled on algebraic curves of low degree for which the criterion of Theorem \ref{thm:invariant} is inconclusive. Such structures can arise from minimal rational curves (see \cite{FH,HM,H2}). In the context of these papers one uses the characteristic conic connection (see also \cite[Sec.\,2]{HL}). In the present three-dimensional framework it is recovered at non-degenerate points as the line field tangent to the canonical lifts of the intrinsic null geodesics (as explained in Section \ref{sec:preliminaries}). Such a connection exists for both flat and non-flat structures. 
The rigidity result in \cite[Cor.\,2.25]{FH} follows from the existence of a frame adapted to the characteristic connection. The existence of such a frame is assumed in part (1) and follows from the cohomological condition $H^0(\CC_0,T\CC_0(1))=0$ in part (2) of \cite[Cor.\,2.25]{FH}. This condition holds when $\CC_0$ is a smooth curve in $\PP^2$ of degree at least five. On the other hand, in our Theorem~\ref{thm:main}, the existence of the adapted frame follows from compatibility with $[\nabla]$ for generic $\CC_0\in\Set$. Let us stress that the above cohomological condition is global and it cannot be satisfied on any sufficiently small arc of $\CC_0$. In our case, the genericity assertion concerns local arcs of immersed curves in $\PP^2$ (both in the smooth and in the holomorphic category). In the following theorem, we use the inflection points of $\CC_0$ to give a proof of local flatness.

\begin{theorem}\label{thm:holom}
Let $\CC_0\subset\PP^2$ be a smooth complex curve of degree $d\geq 3$ and let $(M,\CC)$ be a holomorphic isotrivial cone structure modelled on $\CC_0$. The following conditions are locally equivalent.
\begin{enumerate}
\item The characteristic conic connection is defined on the full fibres, including the directions corresponding to inflection points.
\item There exists a holomorphic projective class $[\nabla]$ on $M$ compatible with the intrinsic null geodesics.
\item $\CC$ is locally flat.
\end{enumerate}
Moreover, if these conditions hold, the compatible projective class is unique and locally flat.
\end{theorem}
For $d\geq 5$, the implication $(1)\Rightarrow(3)$ in Theorem \ref{thm:holom} follows from \cite[Cor.\,2.25, Thm.\,3.2(II), Thm.\,3.3(i)]{FH}. We give a uniform proof for all $d\geq 3$. Additionally, we provide an equivalent characterization of local flatness in terms of projective structures.

For $d=3$ and $d=4$, the implication $(1)\Rightarrow(3)$ answers Question 5.4 in \cite{H4} for the multidegrees $[3]$ and $[4]$, respectively, by ruling out non-flat examples in these two cases. For both models, the theorem also implies that a general minimal rational curve is of locally flat type, by \cite[Prop.\,2.26]{FH} and \cite[Prop.\,2.3]{H4}. For the quartic model, local flatness in this setting was already stated in \cite[Thm.\,1.8]{H2}. We also point out that for $d\geq 4$, the implication $(2)\Rightarrow(3)$ in Theorem \ref{thm:holom} also follows from Theorems~\ref{thm:main} and~\ref{thm:invariant} in view of Proposition~\ref{prop:algebraic}.

\vskip 2ex
Theorems  \ref{thm:main} and \ref{thm:invariant} complement the higher-dimensional rigidity result of \cite{FrK}. For models that are curves, that result holds in dimension at least four and assumes that the structures come from scalar ODEs. As already mentioned, for cone structures in dimension three this is locally automatic on the non-degenerate locus. The compatibility with a projective class is the additional condition. Four-dimensional examples of non-flat, non-metric cone structures include the Cayley structures \cite{KM} and structures modelled on homogeneous ruled surfaces \cite{K3}.

\vskip 2ex
The rest of the paper is organized as follows. Section \ref{sec:preliminaries} is devoted to definitions, constructions and basic facts concerning three-dimensional cone structures. In Section \ref{sec:proof} we prove Theorems \ref{thm:main} and \ref{thm:invariant}. Finally, Section \ref{sec:holom} is devoted to the proof of Theorem \ref{thm:holom}. We also provide there an example, defined on the complex Heisenberg group, with a non-flat structure that does not satisfy (1) in Theorem \ref{thm:holom}. In another example, at the end of the paper, we also explain the importance of holomorphicity in this case.

\subsection*{Acknowledgements.}
This work was partially supported by the Simons Foundation grant (award no.\,SFI-MPS-T-Institutes-00010825) and from State Treasury funds as part of a task commissioned by the Minister of Science and Higher Education under the project “Organization of the Simons Semesters at the Banach Center - New Energies in 2026-2028” (agreement no. MNiSW/2025/DAP/491).

AI disclosure: The main ideas, definitions and methods of proof are due to the author. ChatGPT was used to assist with symbolic computations in Theorem~\ref{thm:invariant}, to explore examples in Section~\ref{sec:holom}, and to improve the English. The author directed and verified this work and takes full responsibility for the mathematical content of the paper.

\section{Preliminaries}\label{sec:preliminaries}
\subsection{Definitions.}
A cone structure on a 3-dimensional manifold $M$ is a smooth field of immersed curves in the projectivized tangent bundle $\PP TM$
\[
M \ni x \mapsto \CC_x \subset \PP(T_x M).
\]  
We denote by $\hat{\CC}_x$ the preimage of $\CC_x$ under the quotient map $q\colon T_x M\setminus \{ 0\} \to \PP(T_x M)$. In other words, $\hat{\CC}_x$ is a cone in the tangent space $T_x M$ for any $x \in M$. A cone structure is \emph{isotrivial} if there exists an immersed curve $\CC_0 \subset \PP^2$ such that, for every $x \in M$, $\CC_x$ is projectively equivalent to $\CC_0$. In this case, we say that $\CC$ is \emph{modelled on $\CC_0$}, or that $\CC$ is \emph{$\CC_0$-isotrivial}.

Two cone structures $\CC_i\subset \PP TM_i$, $i=1,2$, on manifolds $M_1,M_2$ are \emph{(locally) equivalent} if there exists a (local) diffeomorphism $\Phi\colon M_1\rightarrow M_2$ such that $\PP\Phi_*\colon\PP TM_1\to \PP TM_2$ satisfies $\PP\Phi_*(\CC_1)=\CC_2$.

Finally, a $\CC_0$-isotrivial structure is called \emph{flat} if it is locally equivalent to the structure on a vector space obtained by translating $\CC_0$ from the origin to each point of the space.

\begin{remark}
Let us explain the convention adopted below regarding immersed submanifolds. We are given an immersion
\[
\psi_\CC\colon \tilde \CC\to \PP TM,
\]
where $\tilde\CC$ is a smooth $4$-dimensional manifold. Most of the constructions described in the following sections are formally defined on $\tilde\CC$ by pullback via $\psi_\CC$. However, since the considerations are local (both on $M$ and on $\tilde\CC$), for convenience we shall work directly on $\CC\subset \PP TM$, understood as the image of $\tilde\CC$ under $\psi_\CC$, i.e. we shall omit the pull-back via $\psi_\CC$. 

The use of immersed curves also allows us to introduce the weak Whitney $C^\infty$ topology on the space $\mathfrak V$ of curves in $\PP^2$. To be precise, we consider immersions $\gamma\colon I\to\PP^2$, where $I=(-1,1)$ in the smooth case and $I$ is the unit disc in the holomorphic case. The weak Whitney $C^\infty$ topology is understood as the topology of convergence of the parametrizations together with all their derivatives on compact subsets of $I$. For a curve $\CC_0$ given globally, we shall write $\CC_0\in\Set$ if some local parametrization of $\CC_0$ belongs to $\Set$.
\end{remark}

Below, we shall usually assume that we are given a local parametrization of the curves $\CC_x$, $\gamma\colon I\to\PP T_xM$, $\lambda\mapsto\gamma(\lambda)$, where $I\subset\PP^1$. Furthermore, we shall denote by $\varphi\colon I\to T_xM$ a lift of $\gamma$. Most of these constructions are independent on the choice of the lift. Finally, successive derivatives along $\CC_x$ with respect to $\lambda$ will be denoted by primes.

\subsection{Cone structures and third-order ODEs.}
We shall briefly present a canonical construction relating cone structures to third-order scalar ODEs. We follow the viewpoint of \cite{K2} which is slightly different from the one presented in \cite{HS}. To this end, we define two tautological distributions on $\CC$, regarded as a 4-dimensional manifold. The definition is based on the structure of $\CC$ inherited from the projectivized tangent bundle $\PP TM$. We denote by $\pi\colon \CC \to M$ the natural projection onto $M$.

Firstly, we define a line field $\XX$ on $\CC$ by the formula
\[
\XX=\ker\pi_*.
\]
Clearly $\rk\XX=1$.

Secondly, we define $\DD$ pointwise, for any $p\in \CC\subset \PP TM$,
\[
\DD_p=\pi^{-1}_*(p),
\]
where $p$ on the right hand side is understood as a line in $T_{\pi(p)}M$. Note that $\XX \subset \DD$ and $\rk\DD = 2$.

\begin{definition}
Let $\CC$ be a cone structure on $M$, $\dim M=3$. We say that a point $p\in\CC$ is \emph{non-degenerate} if 
\[
\dim [\XX,\DD](p)= 3\qquad\mathrm{and}\qquad \dim [\XX,[\XX,\DD]](p)=4.
\]
\end{definition}
In the above definition, the Lie bracket $[\DD_1,\DD_2]$ of two distributions $\DD_1$ and $\DD_2$ is defined in the standard way as the span of $\DD_1$, $\DD_2$ and of the Lie brackets of all their sections. In particular, $\DD_i \subset [\DD_1,\DD_2]$ for $i=1,2$. Note that non-degeneracy it is an open condition and means that the curves $\CC_x$ are non-degenerate projective curves in a neighbourhood of $p$ with a non-degenerate second fundamental form, i.e. for a parametrization $\gamma\colon (-\varepsilon, \varepsilon)\to \PP T_xM$ of $\CC_x$ around $p$, and its lift $\varphi$ to $T_xM$, the vectors $(\varphi(0),\varphi'(0),\varphi''(0))$ are linearly independent.

\begin{definition}
Let $\CC$ be a cone structure on $M$, $\dim M=3$. A point $p\in\CC$ is called an \emph{inflection point} if $\CC_x$ and the tangent line at $p$ have contact of order at least two, i.e. they have the same 2-jet at $p$ as unparametrized curves.
\end{definition}

Equivalently, if $\gamma$ is a local parametrization of $\CC_x$ and $\varphi$ its lift to $T_xM$, then the vectors $\varphi,\varphi',\varphi''$ are linearly dependent at $p$. In other words, at an inflection point of $\CC_x$, the second rank condition in the definition of non-degeneracy fails. 

\begin{proposition}\label{prop:ode}
Let $\CC$ be a cone structure on $M$, $\dim M=3$. If $\CC$ is non-degenerate at $p\in\CC$ then $\DD$ is locally equivalent to the Engel distribution on $\R^4$, and moreover $\XX$ is transverse to the Cauchy characteristic of $[\DD,\DD]$. Consequently, there are local coordinates $(t,x,y,p)$ on $\CC$ such that
\[
\XX=\spn\{\partial_t+y\partial_x+p\partial_y+F(t,x,y,p)\partial_p\},\qquad \DD=\XX+\spn\{\partial_p\},
\]
for some function $F=F(t,x,y,p)$. Moreover, $\VV=\spn\{\partial_p\}$ is invariantly defined as the Cauchy characteristic of $[\DD,\DD]$. 
\end{proposition}
\begin{proof}
Since $\XX$ is a line subbundle of $\DD$ and $\rk\DD=2$, we have $[\DD,\DD]=[\XX,\DD]$. By the non-degeneracy assumption, $[\DD,\DD]$ has rank three and $[\XX,[\DD,\DD]]=T\CC$. Thus $\DD$ has growth vector $(2,3,4)$ and is locally equivalent to the Engel distribution $\spn\{\partial_p,\partial_t+y\partial_x+p\partial_y\}$. In this form, $\partial_p$ spans the Cauchy characteristic of $[\DD,\DD]$. Moreover $\XX$ is necessarily transverse to the characteristic because $\rk [\XX,[\XX,\DD]]=4$ which implies that it is of the form $\partial_t+y\partial_x+p\partial_y+F(t,x,y,p)\partial_p$ for some function $F$.
\end{proof}

In view of Proposition \ref{prop:ode}, any non-degenerate cone structure in 3 dimensions is locally defined by the equation
\[
x'''=F(t,x,x',x'').
\]
Indeed, the total derivative vector field $X_F=\partial_t+y\partial_x+p\partial_y+F(t,x,y,p)\partial_p$ encodes geometrically the equation on the space of jets $J^2(\R,\R)$ with local coordinates $(t,x,y,p)$, where $y:=x'$ and $p:=x''$. Then, $M$ is recovered as the solution space of the equation, which is given as the quotient space $M:=J^2(\R,\R)/X_F$. The cones in $TM$ are defined by the projection of $\VV:=\spn\{\partial_p\}$ to $M$ along the integral curves of $X_F$. Conversely, by Proposition \ref{prop:ode}, the ODE is recovered from $\CC$ through the pair $(\XX,\DD)$. 
On the other hand, at inflection points there is no such form.

\begin{remark}
The choice of coordinates in Proposition \ref{prop:ode} is by no means canonical. In fact, the corresponding equation is only given up to contact transformations (transformations of the coordinates $(t,x,y)$ preserving the contact form $dx-ydt$ up to a factor; the contact transformations necessarily preserve the Cauchy characteristic $\VV$ as well as $\DD$ -- the canonical objects here). In general, the passage from the coordinates on $M$ to coordinates on $J^2(\R,\R)$ requires integration, as the coordinates on $M$ play the role of constants of integration for the corresponding equation.
\end{remark}

Note that the splitting, established in Proposition \ref{prop:ode},
\[
\DD=\XX\oplus\VV
\]
gives a double fibration picture
\[
M\longleftarrow \CC\longrightarrow\mathcal{T},
\]
where $\mathcal{T}$ denotes the quotient space $\CC/\VV$. In this framework $\mathcal{T}$ can be called the (3-dimensional) \emph{twistor space} of $\CC$. Note that Proposition \ref{prop:ode} establishes local equivalence between $\CC$ and the space $J^2(\R,\R)$ of 2-jets of functions $\R\to\R$. Then $\mathcal{T}$ is locally identified with $J^1(\R,\R)$.

\subsection{Null geodesics and compatible connections.}

In the conformal case, null geodesics are intrinsically defined and do not depend on the choice of Weyl connection. Null geodesics are also intrinsically defined for general non-degenerate cone structures in dimension three.

\begin{definition}
Let $\CC$ be a cone structure on $M$, $\dim M=3$ and let $\VV$ be the Cauchy characteristic of $[\DD,\DD]$ for the associated tautological distribution $\DD$ on $\CC$ defined at non-degenerate points. Projections of the integral curves of $\VV$ to $M$ via $\pi\colon \CC\to M$ are called \emph{null geodesics} of $\CC$.
\end{definition}

\begin{remark}
Notice that, by definition, the twistor space $\mathcal{T}$ becomes the space of null geodesics of $\CC$. Moreover, at the non-degenerate points of $\CC$ the line field $\VV$ agrees with the characteristic conic connection of \cite{FH} (see also \cite{CN}). Indeed, their condition asks for a line in $\DD$, complementary to $\XX$, whose bracket with $\EE=[\DD,\DD]$ lies in $\EE$.
\end{remark}

The following proposition for the Levi-Civita connection follows from \cite{HS2}. The general case holds because all Weyl connections for a given conformal structure have the same unparametrized null geodesics.
\begin{proposition}\label{prop:null}
Let $\CC$ be a cone structure on $M$, $\dim M=3$, defined by the null cones of a conformal structure $[g]$ and let $\nabla$ be a Weyl connection for $[g]$. Then the null geodesics of $\CC$ coincide with the null geodesics of $\nabla$.
\end{proposition}

In the general case we replace Weyl connections with projective structures. These are classes of torsion-free connections having the same unparametrized geodesics. Explicitly, two representatives of a projective class differ by a one-form, i.e.
\[
\hat\nabla_X Y-\nabla_XY=\alpha(X)Y+\alpha(Y)X.
\]
Recall that Definition~\ref{def:comp} in the Introduction defines \emph{compatibility} between projective structures and cone structures by requiring that the null geodesics be geodesics of the projective structure. This notion is central to Theorems~\ref{thm:main} and~\ref{thm:invariant}. Note that, for Lorentzian conformal structures, every compatible projective class contains a Weyl connection for the given conformal structure \cite[Thm.\,1]{MS}. Moreover, such a connection is unique (see \cite[Lemma\,2.2]{Met}, where the proof applies to arbitrary signature).

\subsection{Basic facts on algebraic curves.}

We recall here a few facts concerning algebraic curves in $\PP^2$ (see \cite{Ful}). We shall use B\'ezout's theorem, which says that two complex plane curves of degrees $d_1$ and $d_2$, having no common component, intersect in $d_1d_2$ points counted with multiplicities. In particular, if a homogeneous polynomial vanishes along an arc (real or complex) of an irreducible complex curve, then it is divisible by the defining polynomial of the curve.

Let $\CC_0\subset\PP^2$ be a smooth complex plane curve of degree $d$. We denote by $\mathcal{O}_{\CC_0}(1)$ the restriction of the hyperplane bundle from $\PP^2$ to $\CC_0$ and by $\mathcal{O}_{\CC_0}(k)$ its $k$-th tensor power. Then for any vector bundle $E$ over $\CC_0$ we write $E(k)=E\otimes\mathcal{O}_{\CC_0}(k)$. We have $\deg\mathcal{O}_{\CC_0}(k)=kd$ and, by the adjunction formula, the canonical bundle of $\CC_0$ (i.e. the cotangent bundle in this case) is given by
\[
K_{\CC_0}\simeq\mathcal{O}_{\CC_0}(d-3).
\]
Finally, the number of zeros of a nonzero holomorphic section of a line bundle over $\CC_0$, counted with multiplicities, is equal to the degree of the bundle.

\section{Rigidity for generic model curves}\label{sec:proof}

In this section we prove Theorems \ref{thm:main} and \ref{thm:invariant}. In both cases we choose a local parametrization of $\CC_0\subset\PP^2$ of the following form
\[
\lambda\mapsto(\vp^0(\lambda):\vp^1(\lambda):\vp^2(\lambda)),
\]
i.e. we fix a basis $(v_0,v_1,v_2)$ in the model vector space and then parametrize an arc of $\CC_0$ by choosing a local section of $\hat\CC_0$ in the form $\lambda\mapsto\sum_i\vp^iv_i$. It follows from the isotriviality of $\CC$ that we can chose a local frame $(X_0,X_1,X_2)$ on $M$ such that
\begin{equation}\label{eq:param}
(x,\lambda)\mapsto v(x,\lambda)=\vp^0(\lambda)X_0(x)+\vp^1(\lambda)X_1(x)+\vp^2(\lambda)X_2(x)
\end{equation}
is a local section of the cones $\hat\CC_x$ at each tangent space. We assume that the frame depends smoothly (or holomorphically in the complex case) on $x$.

\begin{proof}[Proof of Theorem \ref{thm:main}]
Let $\nabla$ be a torsion-free connection from the compatible projective class and let $\Gamma^i_{jk}$ be its Christoffel symbols in the frame $(X_0,X_1,X_2)$. Moreover, denote the structure coefficients of that frame by $c^i_{jk}$. Thus
\[
\nabla_{X_j}X_k=\Gamma^i_{jk}X_i,\qquad [X_j,X_k]=c^i_{jk}X_i. 
\]
Moreover, from the torsion-freeness of $\nabla$ we get
\[
\Gamma^i_{jk}-\Gamma^i_{kj}=c^i_{jk}.
\]
Furthermore, we will denote by $S$ the symmetric coefficients
\[
S^i_{jk}=\tfrac{1}{2}(\Gamma^i_{jk}+\Gamma^i_{kj}).
\]

The idea of the proof is to make the frame commute by multiplying all its fields by a nonvanishing function $h$, i.e. $\hat X_i=hX_i$. Note that such a conformal rescaling of the frame gives a parametrization of $\CC$ of the same form as in \eqref{eq:param}. The structure coefficients of the new frame are
\[
\hat c^i_{jk}=h c^i_{jk}+X_j(h)\delta^i_k-X_k(h)\delta^i_j.
\]
Thus we want to show that $c^i_{jk}$ has the form $\alpha_j\delta^i_k-\alpha_k\delta^i_j$. We will then show that the one-form with components $\alpha_j$ is closed, so that one can choose $h$ to make $\hat c^i_{jk}=0$. This idea follows the line of \cite{FrK}.

\vskip 2ex
On $\CC$ we have $\XX=\spn\{\partial_\lambda\}$, $\DD=\spn\{\partial_\lambda,v\}$ and $\EE=[\DD,\DD]=\spn\{\partial_\lambda,v,v_\lambda\}$. There is a function $a$, defined on a non-degenerate arc of $\CC$, such that $L=v+a\partial_\lambda$ spans $\VV$. Then the condition $[L,\EE]\subset\EE$ gives
\begin{equation}\label{eq:adapted-char}
[v,v']+a v''\in\spn\{v,v'\},
\end{equation}
where primes denote derivatives with respect to $\lambda$ and the Lie bracket is computed on $M$ with $\lambda$ fixed. Along an integral curve of $L$, its projection has velocity $v$ and $\dot\lambda=a$. Hence compatibility with $[\nabla]$ gives
\begin{equation}\label{eq:adapted-geo}
\nabla_v v+a v'\in\spn\{v\}.
\end{equation}
Then, since $\vp^i$ depends only on $\lambda$, we have
\[
[v,v']=\sum_{i,j,k}c^i_{jk}\vp^j\vp_\lambda^k X_i,\qquad \nabla_v v=\sum_{i,j,k}\Gamma^i_{jk}\vp^j\vp^k X_i=\sum_{i,j,k}S^i_{jk}\vp^j\vp^k X_i.
\]

Let us define the one-form $\eta=\det(\vp,\vp',\cdot)$ and $\Delta=\det(\vp,\vp',\vp'')=\eta(\vp'')$. Then, along the non-degenerate arc we have $\Delta\ne0$. Moreover, writing $\eta_i=\eta(e_i)$, where $e_i$ is the vector with a $1$ in the $i$th entry and zeros elsewhere, equation \eqref{eq:adapted-char} can be rewritten as
\[
\sum_{i,j,k}\eta_i c^i_{jk}\vp^j\vp_\lambda^k+a\Delta=0.
\]
Similarly, differentiating $\eta$ with respect to $\lambda$ and applying $\eta$ and $\eta_\lambda$ to \eqref{eq:adapted-geo} gives
\[
\sum_{i,j,k}\eta_i\Gamma^i_{jk}\vp^j\vp^k=0,\qquad \sum_{i,j,k}(\eta_\lambda)_i\Gamma^i_{jk}\vp^j\vp^k-a\Delta=0.
\]
Consequently, we can eliminate the coefficient $a$ and write the compatibility condition as
\begin{equation}\label{eq:comp}
\sum_{i,j,k}\eta_i\Gamma^i_{jk}\vp^j\vp^k=0,\qquad \sum_{i,j,k}(\eta_\lambda)_i\Gamma^i_{jk}\vp^j\vp^k
+\sum_{i,j,k}\eta_i c^i_{jk}\vp^j\vp_\lambda^k=0.
\end{equation}
Conversely, equations \eqref{eq:comp} give \eqref{eq:adapted-geo} with $a$ determined by \eqref{eq:adapted-char}. 
\vskip 2ex
From now on, it will be convenient to treat $c^i_{jk}$ and $S^i_{jk}$ as vector-valued bilinear maps sending $u=(u^0,u^1,u^2)$ and $w=(w^0,w^1,w^2)$ to $c(u,w)=\sum_{i,j,k}c^i_{jk}u^jw^ke_i$ and $S(u,w)=\sum_{i,j,k}S^i_{jk}u^jw^ke_i$, respectively.

Note that in \eqref{eq:comp} we can replace $\Gamma^i_{jk}$ by $S^i_{jk}$. Then, the first equation in \eqref{eq:comp} says that $\det(\vp,\vp',S(\vp,\vp))=0$. If it implies that $S(u,u)$ is proportional to $u$ for every $u$, then \eqref{eq:adapted-geo} gives $a=0$ (since $v$ and $v'$ are independent). In that case the second equation in \eqref{eq:comp} says that $\det(\vp,\vp',c(\vp,\vp'))=0$. Therefore, for two independent vectors, $u$ and $w$, we consider the following two linear equations
\begin{equation}\label{eq:test}
\det(u,w,S(u,u))=0,\qquad \det(u,w,c(u,w))=0.
\end{equation}
Now we have
\begin{lemma}\label{lemma:l1}
If $S$ and $c$ solve \eqref{eq:test} for all $u$ and $w$ then 
\begin{equation}\label{eq:solutions}
S(u,w)=\beta(u)w+\beta(w)u,\qquad c(u,w)=\alpha(u)w-\alpha(w)u
\end{equation}
for certain 1-forms $\beta$ and $\alpha$.
\end{lemma}
\begin{proof}
The first equation in \eqref{eq:test} gives $S(u,u)\in\spn\{u\}$, because otherwise we could chose $w$ linearly independent of $u$ such that the determinant is nonzero. Hence, we can write $S(e_i,e_i)=2\beta_i e_i$ for some coefficient $\beta_i$. For $i\ne j$, taking $u=e_i+t e_j$ gives $\beta_i e_i+tS(e_i,e_j)+t^2\beta_j e_j\in\spn\{e_i+t e_j\}$.
Comparing coefficients gives $S(e_i,e_j)=\beta_j e_i+\beta_i e_j$ and this identity proves the first formula with $\beta(e_i)=\beta_i$.

Similarly, the second equation gives $c(u,w)\in\spn\{u,w\}$, so by skew-symmetry we can write $c(e_i,e_j)=a_{ij}e_j-a_{ji}e_i$. For distinct $i,j,k$, the vector $c(e_i,e_j+e_k)$ lies in $\spn\{e_i,e_j+e_k\}$, so $a_{ij}=a_{ik}$. Thus we can set $\alpha(e_i)=a_{ij}$ for any $j\ne i$, which gives the second formula.
\end{proof}

Now we define $\Set$ as consisting of those curves $\CC_0\in\mathfrak V$ for which, along some non-degenerate arc of $\CC_0$, the only solutions $S$ and $c$ of \eqref{eq:test} with $(u,w)=(\vp,\vp')$ are those given by \eqref{eq:solutions}. Recall that $c$ and $S$ depend on $x$ only, while $\vp$ and $\eta$ depend on $\lambda$ only. So, at each $x\in M$ we get a 1-parameter family of equations for $c$ and $S$, parametrized by $\lambda$. 

We shall prove that $\Set$ is open and dense in $\mathfrak V$. In fact, the systems for $S$ and $c$ should have ranks $15$ (i.e. $18$ unknown coefficients of $S$ minus $3$ degrees of freedom of $\beta$) and $6$ (i.e. $9$ unknown coefficients of $c$ minus $3$ degrees of freedom of $\alpha$), respectively. Therefore finitely many pairs suffice to get to the conclusion of the lemma. The full ranks are determined by nonzero minors, which are polynomials in the first jets at finitely many values of $\lambda$. This proves openness. In order to prove density, after an arbitrarily small perturbation of the second jet at one point, we may assume that the curve contains a non-degenerate arc. We then choose sufficiently many distinct points on this arc and perturb their first jets independently, preserving non-degeneracy of the arc. This gives density in the Whitney $C^\infty$ topology.

Now let $\CC_0\in\Set$. Then the first equation in \eqref{eq:comp} implies that $S$ is of the form given by the first formula in \eqref{eq:solutions}. It follows that $a=0$ by \eqref{eq:adapted-geo} and consequently the second equation in \eqref{eq:comp} implies that $c$ is of the form given by the second formula in \eqref{eq:solutions}.

Let $(\theta^0,\theta^1,\theta^2)$ be the dual coframe. Then $d\theta^i=-\alpha\wedge\theta^i$ (it follows from $d\theta^i(X_j,X_k)=-\theta^i([X_j,X_k])$), and taking the exterior derivative gives $d\alpha\wedge\theta^i=0$ for every $i=0,1,2$. Thus $d\alpha=0$, so locally $\alpha=d f$. Taking $h=e^{-f}$ gives $\hat c^i_{jk}=0$, so the frame $\hat X_i=hX_i$ establishes flatness of $\CC$ (c.f. \cite{FH}).

Furthermore, let $\nabla^0$ be the standard flat connection in the local coordinates defined by the commuting frame $\hat X_i$. Since $X_i=e^f\hat X_i$, we have $\nabla^0_{X_j}X_k=\alpha(X_j)X_k$. Since the connections are torsion-free, we have $\Gamma^i_{jk}-S^i_{jk}=\tfrac{1}{2}c^i_{jk}$ and we obtain
\[
\nabla_{X_j}X_k-\nabla^0_{X_j}X_k =\bigl(\beta(X_j)-\tfrac{1}{2}\alpha(X_j)\bigr)X_k+\bigl(\beta(X_k)-\tfrac{1}{2}\alpha(X_k)\bigr)X_j.
\]
Consequently, $\nabla^0$ belongs to the projective class $[\nabla]$.

Finally, in the flat coordinates $\CC$ coincides with the cone structure of a homogeneous linear third-order ODE (on a non-degenerate arc), so we get linearizability of the corresponding third-order equation.
\end{proof}

\begin{remark}
Note that the perturbation argument above applies in the smooth case only. In the holomorphic case we can proceed as in \cite{FrK}, where we differentiate \eqref{eq:test} along $\CC_0$ sufficiently many times with respect to $\lambda$ and evaluate the resulting equations at one point. This gives polynomial rank conditions on a finite jet of $\CC_0$. A non-degenerate arc of a smooth quartic then gives a model for which both ranks are attained, so the set of jets satisfying these conditions is nonempty. We leave the details to the reader and point out that the same differentiation argument is used in the next proof.
\end{remark}


\begin{proof}[Proof of Theorem \ref{thm:invariant}]
Let us recall that any linear third-order ODE given in the form
\[
\vp'''=A_0(\lambda)\vp+A_1(\lambda)\vp'+A_2(\lambda)\vp''
\]
can be put in the canonical Laguerre--Forsyth form
\begin{equation}\label{eq:wil}
\vp'''=-W(\lambda)\vp.
\end{equation}
The parameters $\lambda$ preserving this form constitute a 3-parameter family and are related by the action of $PGL(2)$. Below we call them \emph{projective parameters}, following \cite{K2}. Furthermore, the coefficient $W$ has an invariant meaning, as it transforms covariantly under changes of the projective parameter, and is usually referred to as the Wilczynski invariant. 

Non-degenerate arcs of curves in $\PP^2$ can equivalently be described by linear third-order ODEs (this is the original approach of Wilczy\'nski). We shall now work with a projective parameter along a non-degenerate arc of $\CC_0$. From \eqref{eq:wil} it follows that $\det(\vp,\vp',\vp'')$ is constant along the arc and we can assume, by multiplying the section $\vp$ by a suitable constant, that
\begin{equation}\label{eq:norm}
\det(\vp,\vp',\vp'')=1.
\end{equation}
In other words, denoting $E=(\vp,\vp',\vp'')$ we get
\[
E'=\frac{d}{d\lambda}E=EA,\qquad
A=\begin{pmatrix}
0&0&-W\\
1&0&0\\
0&1&0
\end{pmatrix}.
\]
In the frame $E$, the 1-form $\eta$ from the proof of Theorem \ref{thm:main} is of the form $\eta=e^2E^{-1}$ and $\eta'=-e^1E^{-1}$, where $e^i$ is the dual of $e_i$. Differentiating once more gives $\eta''=e^0E^{-1}$ and $\eta'''=W\eta$.

Now, we shall differentiate the two equations in \eqref{eq:test} with $(u,w)=(\vp,\vp')$ at one point of $\CC_0$. We can assume that $\lambda=0$ at this point and choose the basis in such a way that $E(0)=\Id$.

Let us introduce $p_r=\vp^{(r)}(0)$ and $q_r=\eta^{(r)}(0)$. Moreover, let $W_r=W^{(r)}(0)$. Then
\[
(p_0,p_1,p_2)=(e_0,e_1,e_2),\qquad (q_0,q_1,q_2)=(e^2,-e^1,e^0),
\]
and since $\vp'''=-W\vp$ and $\eta'''=W\eta$, we get by iteration the following formulae
\[
p_{r+3}=-\sum_{j=0}^r\binom rj W_jp_{r-j},\qquad
q_{r+3}=\sum_{j=0}^r\binom rj W_jq_{r-j}.
\]

Consider first the equation $f(\lambda)=\eta(S(\vp(\lambda),\vp(\lambda)))=0$. Note that adding to $S$ a term of the form given by the first formula in \eqref{eq:solutions} does not change the equation. Therefore we can assume that $S^0_{00}=S^1_{11}=S^2_{22}=0$. Then, differentiating at $\lambda=0$ we get successively
\[
\begin{aligned}
f(0)&=S^2_{00}=0,\\
f'(0)&=2S^2_{01}-S^1_{00}=0,\\
f''(0)&=2S^2_{02}+2S^2_{11}-4S^1_{01}=0,\\
f'''(0)&=6S^0_{01}-6S^1_{02}+6S^2_{12}-W_0S^2_{00}=0.
\end{aligned}
\]
We have $15$ unknowns, so we continue up to $f^{(14)}(0)=0$. More precisely, taking as unknowns the coefficients of $u^ju^k$ in $S^i(u,u)$, i.e. $S^i_{jj}$ for $j=k$ and $2S^i_{jk}$ for $j<k$, we get the following $15\times15$ matrix
\[
M_S=\left(\left.(\eta_i\vp^j\vp^k)^{(r)}\right|_{\lambda=0}\right)_{r,(i,j,k)}
=\left(\sum_{a+b+d=r}\frac{r!}{a!b!d!}\,q_a(e_i)p_b^jp_d^k\right)_{r,(i,j,k)},
\]
where $r=0,\ldots,14$ and the triples $(i,j,k)$, $j\le k$, are taken in lexicographic order, with $i=j=k$ omitted. Note that $W_{11}$ occurs only in the last equation, where it gives the term $-W_{11}f(0)$. Thus $\det M_S$ depends only on $W_0,\ldots,W_{10}$.

In order to write the second equation in \eqref{eq:test}, we  can identify the product $u\wedge w$ with the covector $\det(u,w,\cdot)$. Then $c$ is a linear map from the dual space to the model vector space. Denote by $C$ the matrix of this map in the bases $(e^0,e^1,e^2)$ and $(e_0,e_1,e_2)$ and by $Q$ its symmetric part. Thus
\[
C=\begin{pmatrix}
c^0_{12}&c^0_{20}&c^0_{01}\\
c^1_{12}&c^1_{20}&c^1_{01}\\
c^2_{12}&c^2_{20}&c^2_{01}
\end{pmatrix}
\]
and
\[
Q=\tfrac{1}{2}(C+C^T).
\]
Explicitly, for $\xi = u\wedge w=\det(u,w,\cdot)$ we have
\[
Q(\xi,\xi)=\xi(c(u,w))=\det(u,w,c(u,w)).
\]
In particular, it follows that $Q=0$ if and only if $c$ is of the form given by the second formula in \eqref{eq:solutions}. Taking $(u,w)=(\vp,\vp')$ in the second equation in \eqref{eq:test} we get $g(\lambda)=\eta(c(\vp(\lambda),\vp'(\lambda)))=Q(\eta(\lambda),\eta(\lambda))=0$. In this case we have $6$ unknowns (i.e. the coefficients of $\xi_0^2,\xi_0\xi_1,\xi_0\xi_2,\xi_1^2,\xi_1\xi_2$ and $\xi_2^2$ in $Q(\xi,\xi)$). Differentiating the equation as in the case of $S$, we get the following matrix of the equations $g(0)=g'(0)=\cdots=g^{(5)}(0)=0$
\[
M_c=
\begin{pmatrix}
0&0&0&0&0&1\\
0&0&0&0&-1&0\\
0&0&1&2&0&0\\
0&-3&0&0&0&2W_0\\
6&0&0&0&-5W_0&2W_1\\
0&0&11W_0&10W_0&-7W_1&2W_2
\end{pmatrix}.
\]
We can directly compute that $\det M_c=-216W_0$ (c.f. the computation of the osculating conic in \cite{HS}) and we introduce the main formula
\begin{equation}\label{eq:determinant}
\RR(W_0,\ldots,W_{10})=\det M_S\det M_c=-216W_0\det M_S.
\end{equation}
Notice that this is a non-trivial polynomial. To see this, one may take,  for instance, $W=1+\lambda$. Then we get that $p_{r+3}=-p_r-rp_{r-1}$ and $q_{r+3}=q_r+rq_{r-1}$ for $r\ge1$, with $p_3=-p_0$ and $q_3=q_0$. Direct calculations give $\det M_S\neq 0$. 

Assume now that $\RR\ne0$. Then the systems of equations for $S$ and $c$ obtained by differentiation have ranks $15$ and $6$, respectively. Consequently, the only solutions of \eqref{eq:test} along the considered arc are those given by \eqref{eq:solutions}. Thus $\CC_0\in\Set$.
\end{proof}

\begin{remark}
Note that it was observed in \cite{Dub} (see also \cite{DT}) that for a nonlinear third-order equation, the Wilczynski invariant of its linearization along a solution curve coincides with the W\"unschmann invariant of the original equation restricted to that curve, up to normalization. From this point of view, $W$ is the W\"unschmann invariant of the nonlinear ODE associated with a given cone structure $\CC$ as in Section \ref{sec:preliminaries}. In the same way $\RR$ can be understood as a relative contact invariant of third-order ODEs. 
\end{remark}

We conclude this section with the following application of Theorem \ref{thm:invariant} to algebraic curves.
\begin{proposition}\label{prop:algebraic}
Let $\CC_0\subset\PP^2$ be a smooth curve of degree $d\geq 2$. In the real case we assume additionally that the complexification of $\CC_0$ is smooth. If $d\geq 4$, then on any non-degenerate arc of $\CC_0$ there is a point at which $\RR\ne 0$. On the other hand, for $d=2$ and $d=3$, $\RR$ vanishes identically.
\end{proposition}
\begin{proof}
Assume that $\CC_0$ is given by a homogeneous polynomial $P$ of degree $d$. Firstly, we shall consider the case $d\geq 4$. For this, assume that the first equation in \eqref{eq:test} is satisfied for $(u,w)=(\vp,\vp')$ along a non-degenerate arc of $\CC_0$. This means that $S(u,u)$ is tangent to the cone $\hat{\CC}_0$ along the considered arc. It follows that
\[
d P_u(S(u,u))=0
\]
along this arc, where $dP_u$ denotes the differential of $P$ at $u$.

In the real case we now pass to the complexification of $\CC_0$, $P$ and $S$, keeping the same notation. Since $\CC_0$ is smooth and hence irreducible, it follows from Section \ref{sec:preliminaries} that
\[
d P_u(S(u,u))=h(u)P(u)
\]
for some linear form $h$. This can be rewritten as $dP(S(u,u)-\frac{1}{d}h(u)u)=0$. Let $Y(u)=S(u,u)-\frac{1}{d}h(u)u$ and denote by $Y^i$ its components (they are homogeneous of degree two). We would like to show that $dP(Y(u))=0$ for all $u$ implies that $Y(u)$ vanishes identically.

Assume that $Y\neq0$, say $Y^0\neq 0$. By smoothness, the components of $dP$, denoted by $P_i$, have no common zero in $\PP^2$, so $P_1$ and $P_2$ have no common factor by B\'ezout's theorem. Thus, for all but at most two values of $z\in\C$, the curve $\CC^z_{12}=\{P_1+z P_2=0\}$ has no common component with $\{Y^0=0\}$. Indeed, $Y^0$ has degree 2, so it has at most two irreducible factors. Each such factor can divide $P_1+z P_2$ for at most one value of $z$. Otherwise, it would be a common factor of $P_1$ and $P_2$ and we would get a contradiction.

Fix such a $z$. Since $\sum_{i=0,1,2} P_iY^i=0$, on $\CC^z_{12}$ we have
\[
P_0Y^0=P_2(zY^1-Y^2).
\]
It follows that at each zero of $P_2$ on $\CC^z_{12}$, $Y^0$ vanishes with at least the same multiplicity, because $P_0\neq 0$ at these points. We use B\'ezout's theorem once again: on the one hand there are $(d-1)^2$ zeros of $P_2$ on $\CC^z_{12}$; on the other hand there are $2(d-1)$ zeores of $Y^0$ on $\CC^z_{12}$. It follows from the above that we should have $(d-1)^2\leq 2(d-1)$ but this is not true for $d\geq4$ and we get a contradiction. Thus we have proved that $Y=0$. Then the first formula in \eqref{eq:solutions} holds with $\beta=h/(2d)$.

In the real case we now return to the original arc. The functions $\eta_i\vp^j\vp^k$ defining the matrix $M_S$ are thus linearly independent. Since they are analytic in a projective parameter, the determinant $\det M_S$ does not vanish identically. Neither does $\det M_c$, since $\CC_0$ is not a conic. Hence, by analyticity, $\RR\ne 0$ at some point of the arc and we get that $\CC_0\in\Set$ by Theorem \ref{thm:invariant}.

Now, if $d=3$, we can take
\[
S(u,u)=\left(P_1(u),-P_0(u),0\right).
\]
Then $d P_u(S(u,u))=0$ identically, so the first equation in \eqref{eq:test} is satisfied along $\CC_0$. However, since $S\ne 0$ and its third component vanishes identically, $S$ cannot be of the form given by the first formula in \eqref{eq:solutions}. Similarly, for $d=2$ we can take $S(u,u)=(P(u),0,0)$. Thus $\CC_0\notin\Set$ in both cases and consequently $\RR$ vanishes by Theorem \ref{thm:invariant}.
\end{proof}

\section{Smooth plane curves of degree at least three}\label{sec:holom}
\begin{proof}[Proof of Theorem~\ref{thm:holom}]
Let $d$ denote the degree of $\CC_0$. As in Section \ref{sec:proof}, we work in a local frame $(X_0,X_1,X_2)$ adapted to $\CC$, which is now assumed to be holomorphic (see \cite[Def.\,3.10]{H2}). Then we write $v(\lambda)=\sum_i\vp^i(\lambda)X_i$, as before. At non-degenerate points the characteristic conic connection is spanned by $v+a\partial_\lambda$ and \eqref{eq:adapted-char} takes the form
\begin{equation}\label{eq:adapted-char1}
Q(\eta,\eta)+a\Delta=0,
\end{equation}
where $\eta=\det(\vp,\vp',\cdot)$ and $\Delta=\eta(\vp'')$. As before $Q=\tfrac{1}{2}(C+C^T)$, where the columns of $C$ are $c(e_1,e_2)$, $c(e_2,e_0)$ and $c(e_0,e_1)$, as in the proof of Theorem \ref{thm:invariant}.

We first notice that the meaning of condition (1) is that there exists the holomorphic extension of $a$ to the inflection points $\Delta=0$. Indeed, in this case the above equation \eqref{eq:adapted-char1} holds at these points and $v+a\partial_\lambda$ spans a line complementary to $\XX$ in $\DD$.

$(2)\Rightarrow(1)$. Let $\nabla$ be a holomorphic representative of the projective class. Then, \eqref{eq:adapted-geo} in terms of the associated symmetric coefficients $S$ implies
\[
S(\vp,\vp)=b\vp-a\vp'
\]
for some function $b$. Then, since $\vp$ and $\vp'$ are linearly independent also at the inflection points, we can solve the above equation for $a$ and $b$. Thus $a$ extends holomorphically to these points.

$(1)\Rightarrow(3)$. Fix $x\in M$. We shall first show that $a=0$ on $\CC_x$. The idea is to show that $a$ defines a holomorphic section of $T\CC_0(1)$ vanishing at all inflection points of $\CC_0$. For $d\geq 5$ we have $H^0(\CC_0,T\CC_0(1))=0$, whereas for cubics and quartics this space is nonzero (see \cite[Thm.\,3.2(II)]{FH}). We shall see, however, that for all $d\geq 3$ the number of distinct inflection points exceeds the degree of $T\CC_0(1)$.

Indeed, near an inflection point we can choose the basis and the parameter $\lambda$ in such a way that $\vp=(1,\lambda,g(\lambda))$, where the point corresponds to $\lambda=0$ and $g(0)=g'(0)=0$. Then
\[
\eta=(\lambda g'-g,-g',1).
\]
Moreover $\Delta=g''$ and $\eta'=\Delta(\lambda,-1,0)$. Assume that $\Delta$ has a zero of order $r$ at $0$. Since $a$ is holomorphic, equation \eqref{eq:adapted-char1} implies that $Q(\eta,\eta)$ vanishes at $0$. Moreover, its derivative $2Q(\eta,\eta')$ vanishes to order at least $r$, because of the form of $\eta'$ given above. Hence, $Q(\eta,\eta)$ vanishes to order at least $r+1$. Consequently, $a(0)=0$.

Now, for a fixed section $\vp$, both $a\partial_\lambda$ and $\Delta(d\lambda)^3$ are independent of the choice of the parameter. Replacing $\vp$ by $h\vp$ multiplies them by $h$ and $h^3$, respectively. Thus $a$ and $\Delta$ define holomorphic sections of $T\CC_0(1)$ and $\mathcal{O}_{\CC_0}(3)\otimes K_{\CC_0}^{\otimes 3}$, respectively. By adjunction, the degrees of these bundles are $d(4-d)$ and $3d(d-2)$ (see Section \ref{sec:preliminaries}).

Since $\CC_0$ is not a line, $\Delta$ does not vanish identically and has $3d(d-2)$ zeros counted with multiplicities. At a zero of order $r$, the intersection multiplicity of $\CC_0$ with its tangent line is $r+2$ (i.e. the contact order is $r+1$), which is at most $d$ by B\'ezout's theorem. It follows that $r\leq d-2$ and hence there are at least $3d$ distinct inflection points, at each of which $a$ vanishes. Since $3d>d(4-d)$, we get that $a$ vanishes identically.

Now, equation \eqref{eq:adapted-char1} implies that $Q(\eta,\eta)=0$. We shall show that $Q=0$. Firstly, notice that $W\ne 0$ at some non-degenerate point of $\CC_0$ because $\CC_0$ does not lie on a conic. We can choose such a point and normalize $\vp$ as in the proof of Theorem \ref{thm:invariant}. Then, differentiating $Q(\eta,\eta)=0$ up to order five at this point, as in Theorem \ref{thm:invariant}, we get the same system of linear equations for the coefficients of $Q$ with $\det M_c=-216W\ne 0$. Thus $Q=0$ and $c$ is of the form given by the second formula in \eqref{eq:solutions}. We can now rescale the frame to make it commute, as in the proof of Theorem \ref{thm:main} and this proves local flatness.

$(3)\Rightarrow(2)$. In coordinates in which the cones are constant we have $c=0$. Hence $a=0$ at non-degenerate points. Thus the null geodesics are straight lines and the standard flat connection is compatible.

Finally, let $[\nabla]$ be any compatible projective class. In the above coordinates \eqref{eq:adapted-geo} gives $S(u,u)\in\spn\{u\}$ for $u\in\hat\CC_0$. Thus, for any fixed $w$, the homogeneous polynomial
\[
u\mapsto\det(u,w,S(u,u))
\]
of degree three is divisible by the defining polynomial of $\CC_0$. So, it vanishes identically for $d>3$. For $d=3$, since it vanishes also at $u=w$, it vanishes identically for any $w\notin\hat\CC_0$, and hence for all $w$. Thus the first equation in \eqref{eq:test} holds for all $u,w$ and we can conclude as in the proof of Theorem \ref{thm:main}.
\end{proof}

\begin{example}
Let $M$ be the complex Heisenberg group and let $(X_0,X_1,X_2)$ be a left-invariant frame satisfying
\[
[X_1,X_2]=X_0,\qquad [X_0,X_1]=[X_0,X_2]=0.
\]
We use this frame to define a non-flat, isotrivial cone structure modelled on
\[
\CC_0=\{[u_0:u_1:u_2]\in\PP^2\ |\ \ u_1^d=u_0^d+u_2^d\},\qquad d=3,4.
\]
This curve is smooth, and the tangent line $u_1=u_0$ at $[1:1:0]$ has contact of order $d-1$ with the curve.

Near this point take $\vp(t)=(1,g(t),t)$, where $g(t)=(1+t^d)^{1/d}$ and $g(0)=1$. In the notation of the proof,
\[
\eta=(g-tg',-1,g'),\qquad \Delta=-g'',\qquad Q(\eta,\eta)=(g-tg')^2.
\]
Then \eqref{eq:adapted-char1} gives
\[
a=\frac{(g-tg')^2}{g''}=\frac{g(t)}{(d-1)t^{d-2}}.
\]
Thus $a$ has a simple pole for the cubic and a double pole for the quartic at $t=0$. In both cases the limit of the Cauchy characteristic lines (i.e. the characteristic connection) is vertical. Hence condition (1) of Theorem \ref{thm:holom} fails. Consequently, both structures are non-flat and neither admits a compatible projective class.

By Proposition \ref{prop:algebraic}, $\RR$ vanishes identically for the cubic, whereas for the quartic it is nonzero at some point. Thus the quartic belongs to $\Set$ by Theorem \ref{thm:invariant}. This shows that the assumption on the existence of a compatible projective class in Theorem \ref{thm:main} cannot be omitted. Both examples show the importance of the global condition on the fibres in Theorem \ref{thm:holom}.
\end{example}

\begin{example}
In the proof of the implication $(1)\Rightarrow(3)$ in Theorem \ref{thm:holom} we use the fact that $a$ defines a holomorphic section of $T\CC_0(1)$ on the whole complex fibre. Below we show that in the real case $a$ may be regular at all real inflection points but have poles at some non-real inflection points.

Indeed, consider the real Heisenberg group with the same commutation relations as in the example above. As a model we take the following smooth quartic
\[
\CC_0=\{[u_0:u_1:u_2]\in\PP^2\ |\ \ u_0^4+u_2^4+2u_1^2u_2^2=u_1^4\}.
\]
All real points of $\CC_0$ belong to the affine chart $u_1=1$. In this chart the equation of $\CC_0$ reads
\[
u_0^4+u_2^4+2u_2^2=1.
\]
Near a point with $u_0\ne 0$ take $\vp(t)=(g(t),1,t)$, where $g(t)$ is a local branch of $(1-2t^2-t^4)^{1/4}$. As in the previous example, we get
\[
\eta=(1,tg'-g,-g'),\qquad \Delta=g''=-\frac{g^4+6t^2}{g^7},\qquad Q(\eta,\eta)=1.
\]
Then \eqref{eq:adapted-char1} gives
\[
a=-\frac{1}{g''}=\frac{g^7}{g^4+6t^2}.
\]
Near the two real points with $u_0=0$ take $\vp(t)=(t,1,h(t))$, where $h(t)=\pm\sqrt{\sqrt{2-t^4}-1}$. In this case
\[
\eta=(h',h-th',-1),\qquad \Delta=-h'',\qquad Q(\eta,\eta)=(h')^2.
\]
Consequently,
\[
a=\frac{(h')^2}{h''}=-\frac{t^4h(1+h^2)}{t^4+6h^2}.
\]
Thus $a$ is regular on the real curve. It vanishes at the real inflection points given by $u_0=0$. On the other hand, $a$ has poles at the non-real inflection points given by $u_0^4+6u_2^2=0$. Indeed, substituting $u_0^4=-6u_2^2$ in the equation of the quartic gives $u_2^4-4u_2^2-1=0$, so $u_0\ne 0$ at these points.

Notice that the above quartic is smooth also after complexification. Thus $\CC_0\in\Set$ by Proposition \ref{prop:algebraic} and Theorem \ref{thm:invariant}. If there were a compatible projective class, the proof of Theorem \ref{thm:main} would give $a=0$ on a non-degenerate arc, whereas $a\ne 0$ whenever $u_0\ne 0$. Hence, in the real case, the existence of a characteristic conic connection on the full real fibres does not imply the existence of a compatible projective class, even for $\CC_0\in\Set$.
\end{example}


\begin{thebibliography}{10}
\bibitem{CN} A. \v{C}ap, K. Neusser, \textit{Geometry of conic connections}, arXiv:2607.03604 (2026).

\bibitem{Dub} B. Doubrov, \textit{Generalized Wilczynski invariants for non-linear ordinary differential equations}, in Symmetries and Overdetermined Systems of Partial Differential Equations, IMA Vol. Math. Appl. 144, Springer, New York (2008), 25--40.

\bibitem{DT} M. Dunajski, P. Tod, \textit{Paraconformal geometry of $n$th-order ODEs, and exotic holonomy in dimension four}, J. Geom. Phys. 56 (2006), 1790--1809.

\bibitem{FH} B. Fu, J.-M. Hwang, \textit{Isotrivial VMRT-structures of complete intersection type}, Asian J. Math. 22 (2018), no.~2, 333--354.

\bibitem{HKM} S. Hawking, A. King, P. McCarthy, \textit{A new topology for curved space-time which incorporates the causal, differential, and conformal structures}, J. Math. Phys. 17, 174--181 (1976).

\bibitem{FrK} T. Frelik, W. Kry\'nski, \textit{Rigidity theorems for cone structures}, arXiv:2608.12907 (2026).

\bibitem{FKN} S. Frittelli, C. Kozameh, E. T. Newman, \textit{Differential geometry from differential equations}, Comm. Math. Phys. 223(2), 383--408 (2001).

\bibitem{Ful} W. Fulton, \textit{Algebraic Curves: An Introduction to Algebraic Geometry}, W. A. Benjamin (1969).

\bibitem{HS} J. Holland, G. Sparling, \textit{Causal geometries and third-order ordinary differential equations}, arXiv:1001.0202 [math.DG] (2010).

\bibitem{HS2} J. Holland, G. Sparling, \textit{Causal geometries, null geodesics, and gravity}, arXiv:1106.5254 [math.DG] (2011).

\bibitem{HM} J.-M. Hwang, N. Mok, \textit{Varieties of minimal rational tangents on uniruled projective manifolds}, in
Several complex variables (Berkeley, CA, 1995–1996), 351–389, MSRI Publ. 37, Cambridge Univ. Press,
Cambridge, 1999.

\bibitem{H2} J.-M. Hwang, \textit{Varieties of minimal rational tangents of codimension~1}, Ann. Sci. \'Ec. Norm. Sup\'er. (4), 46(4) (2013) 629--649.

\bibitem{H4} J.-M. Hwang, \textit{Geometry of neighborhoods of minimal rational curves}, arXiv:2605.24303 (2026).

\bibitem{HL} J.-M. Hwang, Q. Li, \textit{Minimal rational curves on equivariant compactifications of symmetric spaces}, Int. Math. Res. Not. IMRN (2026), no. 1.

\bibitem{KM} W. Kry\'nski, O. Makhmali, \textit{The Cayley cubic and differential equations}, J. Geom. Anal. 31 (2021) 6219--6273.

\bibitem{K2} W. Kry\'nski, \textit{On equivalence of systems of differential equations}, Annales Pol. Math. 134 (2025), 153--186.

\bibitem{K3}  W. Kry\'nski, \textit{Cone structures and path geometries with constant torsion}, arXiv:2508.10564 (2025).

\bibitem{M} O. Makhmali, \textit{Differential Geometric Aspects of Causal Structures}, PhD thesis, McGill University (2016).

\bibitem{MS} V. S. Matveev, E. Scholz, \textit{Light cone and Weyl compatibility of conformal and projective structures}, Gen. Relativ. Gravit. 52 (2020), article 66.

\bibitem{Met} T. Mettler, \textit{Extremal conformal structures on projective surfaces}, Ann. Sc. Norm. Super. Pisa Cl. Sci. (5) 20 (2020), 1621--1663.

\bibitem{R} M. Rainer, \textit{Cones and causal structures on topological and differentiable manifolds}, J. Math. Phys. 40 (1999), no. 12, 6589--6597.

\bibitem{S} I. E. Segal,  \textit{Mathematical cosmology and extragalactic astronomy}, Academic Press, New York-London, 1976. Pure and Applied Mathematics, Vol. 68.

\bibitem{T} K. P. Tod, \textit{Einstein-Weyl spaces and third-order differential equations}, J. Math. Phys. 41(8), 5572--5581 (2000).

\bibitem{Wun} K. W\"unschmann, \textit{\"Uber Ber\"uhrungsbedingungen bei Integralkurven von Differentialgleichungen}, Inauguraldissertation, Leipzig (1905). 

\end{thebibliography}
\end{document}